\documentclass[11pt,a4paper]{amsart}
\usepackage[T1]{fontenc}
\usepackage{lmodern}
\usepackage[width=150mm,height=237mm,centering]{geometry}
\usepackage{amsmath,amssymb}
\usepackage{microtype}
\usepackage{enumitem}
\usepackage{tikz}
\usepackage[hidelinks]{hyperref}
\usepackage{todonotes}
\newtheorem{theorem}{Theorem}
\newtheorem{observation}[theorem]{Observation}
\newtheorem{lemma}[theorem]{Lemma}
\newtheorem{proposition}[theorem]{Proposition}
\newtheorem{question}{Question}
\newcommand{\K}{\mathcal K}
\newcommand{\Trees}{\mathfrak T}
\newcommand{\F}{\{0,1\}}
\newcommand{\str}[1]{\mathbf{#1}}
\newcommand{\lev}{\lambda}
\newcommand{\Emb}{\operatorname{Emb}}
\newcommand{\Aut}{\operatorname{Aut}}
\newcommand{\Age}{\operatorname{Age}}
\newcommand{\abs}[1]{\lvert #1\rvert}
\newcommand{\word}[1]{\mathtt{#1}}
\newcommand{\arxiv}[1]{\href{https://arxiv.org/abs/#1}{arXiv:#1}}

\title{A counterexample to the Ramsey expansion conjecture}

\author{Manuel Bodirsky}
\address{Institut f\"ur Algebra, Technische Universit\"at Dresden, Dresden, Germany}
\email{manuel.bodirsky@tu-dresden.de}
\author{Jan Hubi\v{c}ka}
\address{Department of Applied Mathematics, Faculty of Mathematics and Physics, Charles University, Prague, Czechia}
\email{hubicka@kam.mff.cuni.cz}
\author{Mat\v{e}j Kone\v{c}n\'y}
\address{Department of Applied Mathematics, Faculty of Mathematics and Physics, Charles University, Prague, Czechia}
\email{matej@kam.mff.cuni.cz}


\thanks{Manuel Bodirsky was supported by the European Research Council (ERC)
under the European Union's Horizon Europe programme (ERC Synergy Grant
101071674, POCOCOP).
Jan Hubi\v{c}ka was supported by project 25-15571S of the Czech Science
Foundation (GA\v{C}R).
Views and opinions expressed are however those of the authors only and
do not necessarily reflect those of the European Union or the European
Research Council Executive Agency. Neither the European Union nor the
granting authority can be held responsible for them.}
\date{}
\hypersetup{pdftitle={A counterexample to the Ramsey expansion conjecture},
  pdfauthor={Manuel Bodirsky, Jan Hubi\v{c}ka, and Mat\v{e}j Kone\v{c}n\'y}}
\begin{document}

\begin{abstract}
We construct a relational finitely bounded strong amalgamation class with no
precompact Ramsey expansion.
\end{abstract}
\maketitle

\section{Introduction}\label{sec:intro}
A structure
is \emph{homogeneous} if every isomorphism between two of its finite
substructures extends to an automorphism.
Bodirsky, Pinsker and Tsankov~\cite[Problem~27]{BPT} asked whether
every homogeneous structure in a finite relational language admits
a homogeneous Ramsey expansion in a finite relational language.
Bodirsky~\cite[Conjecture~1.1]{B} called this the Ramsey expansion
conjecture. Mottet and Pinsker~\cite[Question~2]{MP} asked whether
such an expansion can be chosen to be finitely bounded
if the original structure is finitely bounded. We give a counterexample to both questions.
This also answers a question of Rydval~\cite[Question~3]{Rydval}
in the negative.

\begin{theorem}\label{thm:main}
There is a finitely bounded strong amalgamation class $\K$ in a
language with one unary and one quaternary relation such that
some two-element member of $\K$ has infinite Ramsey degree.
\end{theorem}

In 2019, Evans, Hubi\v{c}ka and Ne\v{s}et\v{r}il~\cite[Theorem~1.2]{EHN}
disproved a related conjecture of Nguyen Van Th\'e~\cite[Conjecture~1]{NVT},
which asserted that every countable $\omega$-categorical homogeneous
structure admits a precompact Ramsey expansion. Their counterexample is based
on Hrushovski's $\omega$-categorical sparse graph, which has no
homogeneous presentation in a finite relational language. They asked whether every countable homogeneous
structure in a finite relational language admits an $\omega$-categorical
expansion with extremely amenable automorphism group~\cite[Question~7.1]{EHN}.
Our example also answers this question in the negative.

More recently, Brenner, Hubi\v{c}ka, Jahel and Ne\v{s}et\v{r}il~\cite{BHJN}
constructed three strong amalgamation classes in finite languages
with functions. None of the three admits a precompact Ramsey
expansion. Their Fra\"iss\'e limits are combinatorially simpler than
Hrushovski's graph, but they too require an infinite relational
language for homogeneity. One of their examples (BANANA) also answers
a question discussed by Ivanov~\cite{Ivanov}
(see~\cite[Question~7.3]{EHN}) in the negative.

Our example consists of the leaves of two binary trees, one red
and one blue, sharing a chain of levels which they read in opposite
directions. We represent the leaves by binary words. For $m\ge2$ we
colour a red--blue pair by the number of positions where both words
have a one, modulo $m$. All $m$ colours occur in every copy of the
two full trees of height $2m-3$.

\section{Preliminaries}

For more details, see e.g.~\cite{HK}. We denote by
$\Emb(\str A,\str B)$ the set of \emph{embeddings} of $\str A$ into
$\str B$, that is, injections $A\to B$ preserving and reflecting
all relations.
We write $A$ for the vertex set of $\str A$ and $\Age(\str A)$
for the class of all finite structures that embed into $\str A$.

Let $\K$ be a hereditary class of finite structures in a relational
language $L$. It is \emph{finitely bounded} if it can be described by forbidding embeddings from finitely
many finite structures. It has \emph{strong amalgamation}
if every two members with a common substructure $\str A$ embed into
some $\str C\in\K$ by maps which agree on $A$ and whose images
intersect precisely in the image of $A$.

For positive integers $r,t$ we write
$\str C\longrightarrow(\str B)^{\str A}_{r,t}$ if every $r$-colouring
of $\Emb(\str A,\str C)$ uses at most $t$ colours on
$f\circ\Emb(\str A,\str B)$ for some $f\in\Emb(\str B,\str C)$.
The \emph{Ramsey degree} $t_\K(\str A)$ of $\str A\in\K$ is the
least positive integer $t$ such that
\[
 (\forall\str B\in\K)(\forall r\ge1)(\exists\str C\in\K)
 \quad\str C\longrightarrow(\str B)^{\str A}_{r,t}.
\]
If no such $t$ exists, we put $t_\K(\str A)=\infty$.
We call $\K$ \emph{Ramsey} if all its Ramsey degrees are one.

An \emph{expansion} of $\K$ is a hereditary class $\K^+$ in a
relational language $L^+\supseteq L$ whose $L$-reducts form $\K$.
It is \emph{precompact} if every $\str A\in\K$ has only finitely
many expansions in $\K^+$ on the vertex set $A$.

If $\K^+$ is precompact and Ramsey, this number bounds $t_\K(\str A)$ from above (apply the Ramsey
property once for each expansion of $\str A$).
Thus the class in Theorem~\ref{thm:main} admits no precompact
Ramsey expansion.
We call a homogeneous
structure finitely bounded or Ramsey if its age is, and a homogeneous
expansion precompact if the corresponding expansion of ages is
precompact. (Every expansion in a finite relational language is precompact.)

\section{Two trees}\label{sec:trees}

Let $L$ be the language consisting of a unary predicate $U$ and a
quaternary relation $R$. In an $L$-structure $\str{A}$ we call the
elements of $X_A=U^{\str{A}}$ \emph{red leaves} and those of
$Y_A=A\setminus X_A$ \emph{blue leaves}. Let $\K$ be the class of all
finite $L$-structures satisfying the following two conditions.
\begin{enumerate}[label=\textup{(\roman*)},leftmargin=*]
\item $R$ is a total preorder on the unordered pairs in
$\binom{X_A}{2}\sqcup\binom{Y_A}{2}$ and is false on all other
inputs. Its equivalence classes form a chain $\Lambda(\str{A})$
of \emph{levels}. The level of a pair $\{a,b\}$ is also called its \emph{split}, and denoted by
$\lev(a,b)$. Thus, $R(a,b,c,d)$ holds precisely when both splits
are defined and $\lev(a,b)\le\lev(c,d)$.
\item On three distinct red leaves the minimum of the three splits
occurs exactly twice. On three distinct blue leaves the maximum
occurs exactly twice.
\end{enumerate}

\begin{observation}\label{obs:bounds}
The class $\K$ is finitely bounded. In fact, a finite $L$-structure
belongs to $\K$ if and only if all its induced substructures on at
most six vertices do.
\end{observation}
\begin{proof}
Both conditions are hereditary. A failure of transitivity in~\textup{(i)}
involves three pairs, hence at most six vertices. All other failures
of~\textup{(i)} and~\textup{(ii)} involve at most four vertices.
\end{proof}

\subsection*{Full trees}
For $n\ge0$ write $[n]$ for $\{1,\ldots,n\}$ and $V_n$ for $\F^n$. We write
a word $w\in V_n$ as $w_1\cdots w_n$, where $w_j$ is its $j$th bit.
We denote concatenation of words by juxtaposition.

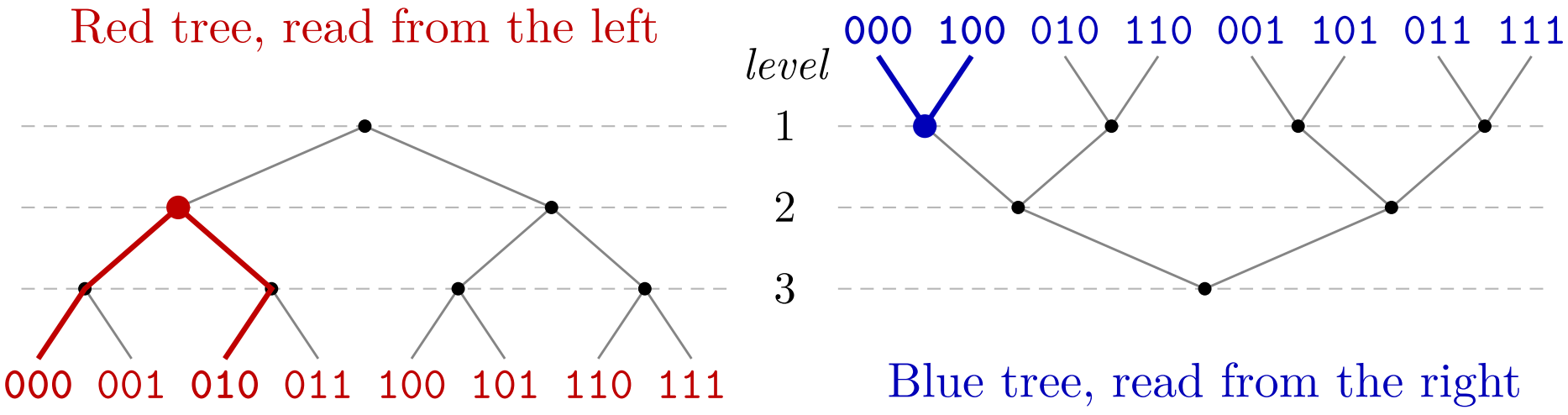
\begin{figure}[ht]
\centering
\begin{tikzpicture}[x=0.735cm,y=0.64cm,
  edge/.style={draw=black!48,line width=.54pt},
  redpath/.style={draw=red!75!black,line width=1.2pt},
  bluepath/.style={draw=blue!72!black,line width=1.2pt},
  split/.style={circle,inner sep=0pt,minimum size=3.0pt,fill=black}]
  \foreach \h/\k in {2/1,1/2,0/3}{
    \draw[black!28,densely dashed] (-.18,\h)--(7.43,\h);
    \draw[black!28,densely dashed] (8.57,\h)--(16.18,\h);
    \node[font=\small] at (8,\h) {$\k$};
  }
  \node[font=\small\itshape] at (8,2.77) {level};
  \foreach \dx/\dy in {0/1,9/-1}{
    \begin{scope}[shift={(\dx,1)},yscale=\dy]
      \draw[edge] (1.5,0)--(3.5,1)--(5.5,0);
      \foreach \u in {1.5,5.5}{
        \draw[edge] (\u-1,-1)--(\u,0)--(\u+1,-1);
      }
      \foreach \u in {.5,2.5,4.5,6.5}{
        \draw[edge] (\u-.5,-1.86)--(\u,-1)--(\u+.5,-1.86);
      }
      \foreach \u/\v in {3.5/1,1.5/0,5.5/0,.5/-1,2.5/-1,4.5/-1,6.5/-1}{
        \node[split] at (\u,\v) {};
      }
    \end{scope}
  }
  \draw[redpath] (0,-.86)--(.5,0)--(1.5,1)--(2.5,0)--(2,-.86);
  \draw[bluepath] (9,2.86)--(9.5,2)--(10,2.86);
  \fill[red!75!black] (1.5,1) circle[radius=2.65pt];
  \fill[blue!72!black] (9.5,2) circle[radius=2.65pt];
  \foreach \i/\u/\v in {0/000/000,1/001/100,2/010/010,3/011/110,
                          4/100/001,5/101/101,6/110/011,7/111/111}{
    \pgfmathtruncatemacro{\hot}{(\i==0)||(\i==2)}
    \ifnum\hot=1 \def\labelfont{\small\bfseries}\else\def\labelfont{\small}\fi
    \node[font=\labelfont,text=red!75!black] at (\i,-1.18) {\texttt{\u}};
    \pgfmathtruncatemacro{\hot}{(\i==0)||(\i==1)}
    \ifnum\hot=1 \def\labelfont{\small\bfseries}\else\def\labelfont{\small}\fi
    \node[font=\labelfont,text=blue!72!black] at (\i+9,3.18) {\texttt{\v}};
  }
  \node[text=red!75!black] at (3.5,3.18) {Red tree, read from the left};
  \node[text=blue!72!black] at (12.5,-1.18) {Blue tree, read from the right};
\end{tikzpicture}
\caption{In $\str{T}_3$ the highlighted red leaves $a=\word{000},b=\word{010}$ split at level $2$
and the highlighted blue leaves $c=\word{000},d=\word{100}$ at level $1$. Then $R(c,d,a,b)$ holds
but $R(a,b,c,d)$ does not.}
\label{fig:trees}
\end{figure}

Define an $L$-structure $\str{T}_n$ as follows. Its vertex set is
$\{\mathsf r,\mathsf b\}\times V_n$ and
$U^{\str{T}_n}$ is $\{\mathsf r\}\times V_n$. We refer to a leaf by its
word whenever its colour is clear. For distinct leaves $u,v$ of
the same colour put
\[
 \lev(u,v) :=
 \begin{cases}
  \min\{j\in[n]:u_j\ne v_j\}&\text{if $u,v$ are red},\\
  \max\{j\in[n]:u_j\ne v_j\}&\text{if $u,v$ are blue}.
 \end{cases}
\]
The relation $R^{\str{T}_n}(a,b,c,d)$ holds if and only if both
splits are defined and $\lev(a,b)\le\lev(c,d)$. See Figure~\ref{fig:trees}.

For three distinct red words, the first nonconstant bit separates
one word from the other two. The same holds for three distinct
blue words when read from the right. Thus $\str{T}_n\in\K$. In particular,
$\str{T}_0$ consists of one red and one blue leaf.

Note that since an embedding $f\colon\str{A}\to\str{B}$ in $\K$ preserves
and reflects $R$, the map
\[
 f_*\colon\Lambda(\str{A})\longrightarrow\Lambda(\str{B}),\qquad
 \lev(a,b)\longmapsto\lev(f(a),f(b))
\]
is well defined and strictly increasing. Write $\Lambda(f)$ for its
image, the subchain of levels occupied by pairs in $f[A]$.
For an inclusion $\str{A}\subseteq\str{B}$ we identify
$\Lambda(\str{A})$ with this subchain. We have
$\Lambda(\str{T}_n)=[n]$ since every position occurs as a split.

\begin{lemma}\label{lem:extend}
Let $\str{A}\subseteq\str{B}\in\K$ and let
$f\colon\str{A}\to\str{T}_n$ be an embedding.
For every increasing injection $h\colon\Lambda(\str{B})\to[n]$
extending $f_*$ there is an embedding
$g\colon\str{B}\to\str{T}_n$ such that
$g|_A=f$ and $g_*=h$.
\end{lemma}
\begin{proof}
Choose a chain
$\str A=\str A_0\subseteq\cdots\subseteq\str A_k=\str B$ with
$\abs{A_i\setminus A_{i-1}}=1$ for $1\le i\le k$ and put
$h_i := h|_{\Lambda(\str A_i)}$. Then $h_0=f_*$ and each $h_i$ extends
$h_{i-1}$. Starting with $f_0=f$, we extend $f_{i-1}$ to an embedding
$f_i\colon\str A_i\to\str T_n$ with $(f_i)_*=h_i$ as follows.

Let $v$ be the unique element of $A_i\setminus A_{i-1}$ and suppose
that $v$ is red. If $\str A_{i-1}$ has no red leaf, we can send $v$
to any red word.
Otherwise, choose a red leaf $a\in A_{i-1}$ with $\lev(v,a)$ as
large as possible. To obtain $f_i(v)$, flip the bit of $f_{i-1}(a)$
at position $s:=h_i(\lev(v,a))$ and leave all other bits unchanged.
In particular, $\lev(f_i(v),f_i(a))=s$.
For any other red leaf $b\in A_{i-1}$ put
$t:=\lev(f_i(a),f_i(b))=h_i(\lev(a,b))$.
If $s=t$, then $\lev(v,a)=\lev(a,b)$, so~\textup{(ii)} gives
$\lev(v,b)>\lev(v,a)$, contrary to our choice of $a$.
Thus $s\ne t$, and the first difference between $f_i(v)$ and
$f_i(b)$ is at
\[
  \min\{s,t\}=h_i(\lev(v,b)),
\]
where the equality follows from~\textup{(ii)}.
For a blue leaf the argument is the same, with first differences
replaced by last differences and the roles of minima and maxima
interchanged. In either case $f_i$ realises all the prescribed
splits. Since $h_i$ is strictly increasing, $f_i$ is an embedding
with $(f_i)_*=h_i$.
Finally, take $g:=f_k$.
\end{proof}

Taking $\str{A}$ empty shows that every member of $\K$ embeds in
some $\str{T}_n$.

\begin{proposition}\label{prop:strong}
The class $\K$ has strong amalgamation.
\end{proposition}
\begin{proof}
Given $\str{B}_1,\str{B}_2\in\K$ with a common substructure $\str{A}$,
merge their chains of levels, identifying only the two copies of $\Lambda(\str{A})$. Identify the resulting chain with $[n]$, where
\[
 n:=\abs{\Lambda(\str{B}_1)}+\abs{\Lambda(\str{B}_2)}
   -\abs{\Lambda(\str{A})}.
\]
The corresponding injections $h_i\colon\Lambda(\str{B}_i)\to[n]$
agree on $\Lambda(\str{A})$. By repeated applications of Lemma~\ref{lem:extend} we can first embed
$\str{A}$ in $\str{T}_n$ using this common restriction, and then extend
the embedding to embeddings
$f_i\colon\str{B}_i\to\str{T}_n$ with $(f_i)_*=h_i$
for $i\in\{1,2\}$. The resulting amalgam need
not be strong.

To obtain a strong amalgam, put $n':=n+2$ and define
colour-preserving maps $f_i'\colon B_i\to T_{n'}$ by
\[
 f_1'(v):=0f_1(v)0,\qquad
 f_2'(v):=
 \begin{cases}
  0f_2(v)0 & \text{if }v\in A,\\
  0f_2(v)1 & \text{if }v\in X_{B_2}\setminus A,\\
  1f_2(v)0 & \text{if }v\in Y_{B_2}\setminus A.
 \end{cases}
\]
Since red splits are first differences and blue splits are last
differences, we have
\[
 \lev(f_i'(u),f_i'(v))=\lev(f_i(u),f_i(v))+1
\]
for every pair of distinct leaves $u,v$ of the same colour in
$\str{B}_i$. Thus both $f_i'$ are embeddings. They agree on $A$,
and every leaf in $B_2\setminus A$ has a one at an endpoint
where all words in $f_1'[B_1]$ have a zero. Hence
\[
 f_1'[B_1]\cap f_2'[B_2]=f_1'[A].\qedhere
\]
\end{proof}

\section{A pair with infinite Ramsey degree}\label{sec:colour}
In this section we will prove that $\str T_0$ has infinite Ramsey degree. More concretely, we will prove that for every $m\ge2$ and for every $\str C\in \K$ there is an $m$-colouring $\chi$ of $\Emb(\str T_0, \str C)$ such that $\chi$ is surjective on $f\circ \Emb(\str T_0,\str T_{2m-3})$ for every embedding $f\colon \str T_{2m-3}\to \str C$.

Since every member of $\K$ embeds into some $\str T_N$, we can assume that $\str C = \str T_N$ for some $N\ge0$. Fix $m\ge2$ and $N\ge0$. Note that an embedding $\str{T}_0\to\str{T}_N$ can be identified with a red word $x$ and a blue word $y$. Using this identification, define a colouring $\chi_m\colon\Emb(\str T_0,\str T_N)\to \mathbb Z_m$ by
\[
        \chi_m(x,y):=\sum_{j=1}^N x_j\cdot y_j\pmod m.
\]

Interestingly, this colouring is given by the same formula as the
BANANA colouring in~\cite[Section~5.3]{BHJN}, though we
work in a different class. The proof below, on the other
hand, is closer to the one for Boolean--BANANA
in~\cite[Section~5.1]{BHJN} (in both cases we use the fact
that a nonempty proper subset of a cyclic group cannot be
invariant under translation by a generator).

\begin{proposition}\label{prop:colours}
For every embedding $f\colon\str T_{2m-3}\to\str T_N$ there is a red
leaf $u$ in the copy $f[T_{2m-3}]$ such that $\chi_m(u,v)$ takes
all $m$ values as $v$ ranges over the blue leaves of this copy.
\end{proposition}
\begin{proof}
Put $n:=2m-3$ and pull $\chi_m$ back along $f$ by setting
\[
 c(x,y):=\chi_m(f(\mathsf r,x),f(\mathsf b,y))\qquad(x,y\in V_n).
\]
It suffices to find $x$ for which $c(x,\cdot)$ takes all $m$ values.

For each red word $x$ we start with the blue word identical to $x$
and allow its bits to vary one by one from left to right. More
precisely, for $0\le i\le n$ put
\[
 C_i(x):=\{c(x,y):y\in V_n,\ y_j=x_j\text{ for all }j>i\}.
\]
Thus $C_0(x)=\{c(x,x)\}\subseteq C_1(x)\subseteq\cdots\subseteq C_n(x)$,
where $C_n(x)$ is the set of all colours attained by $c(x,\cdot)$.

Suppose that $\abs{C_n(x)}\le m-1$ for every $x$. We claim that at
each step $i$ at least half the red words gain a colour, that is,
$C_{i-1}(x)\subsetneq C_i(x)$ for at least $2^{n-1}$ words $x$.

Fix $i\in[n]$ and pair the red words that differ only at position $i$.
Consider one such pair $x^0,x^1$, with $x^b_i=b$ for $b\in\F$, and put
\[
 Y_b :=\{y\in V_n:y_j=x^b_j\text{ for all }j\ge i\}.
\]
Since $x^0$ and $x^1$ agree at all positions greater than $i$,
we have, for each $b\in\F$,
\[
 C_{i-1}(x^b)=\{c(x^b,y):y\in Y_b\}
 \quad\text{and}\quad
 C_i(x^b)=\{c(x^b,y):y\in Y_0\cup Y_1\}.
\]

Put $s:=f_*(i)$ and choose $y^0\in Y_0$ and $y^1\in Y_1$. Write
$u^b:=f(\mathsf r,x^b)$ and $v^b:=f(\mathsf b,y^b)$ for $b\in\F$.
Since $x^0,x^1$ first differ at $i$ and $y^0,y^1$ last differ at $i$,
the red words $u^0,u^1$ first differ at $s$ and the blue words
$v^0,v^1$ last differ at $s$. Thus $u^0_j=u^1_j$ for $j<s$ and
$v^0_j=v^1_j$ for $j>s$, so in $\mathbb Z_m$ we have
\[
\begin{aligned}
 &\bigl(c(x^0,y^1)-c(x^0,y^0)\bigr)
  -\bigl(c(x^1,y^1)-c(x^1,y^0)\bigr)\\
 &\qquad=\sum_{j=1}^N(u^0_j-u^1_j)(v^1_j-v^0_j)
  =(u^0_s-u^1_s)(v^1_s-v^0_s)=:\delta.
\end{aligned}
\]
Both factors in the last product are $\pm1$. Moreover, any two
distinct blue words in the same $Y_b$ last differ at some $j<i$,
so their images under $f$ last differ at $f_*(j)<s$. Hence the bit
$v^b_s$ depends only on $b$, and $\delta$ is the same for all
choices of $y^0\in Y_0$ and $y^1\in Y_1$.

Suppose $x^1$ gains no colour. Then for every $y^0\in Y_0$ we can
choose $y^1\in Y_1$ with $c(x^1,y^1)=c(x^1,y^0)$. The identity above
gives $c(x^0,y^1)=c(x^0,y^0)+\delta$. Hence
\[
 C_i(x^0)\supseteq C_{i-1}(x^0)\cup\bigl(C_{i-1}(x^0)+\delta\bigr).
\]
Since $C_{i-1}(x^0)$ is a nonempty proper subset of $\mathbb Z_m$
and $\delta$ generates $\mathbb Z_m$, the word $x^0$ gains a colour.

Thus at least one word in each pair gains a colour, proving the
claim. Each red word starts with one colour and gains at most $m-2$
colours in total. Counting the gains over all $n$ steps gives
\[
 n2^{n-1}\le\sum_{x\in V_n}\bigl(\abs{C_n(x)}-1\bigr)
 \le (m-2)2^n,
\]
contrary to $n=2m-3$.
\end{proof}

\begin{proof}[Proof of Theorem~\ref{thm:main}]
By Observation~\ref{obs:bounds} and Proposition~\ref{prop:strong},
$\K$ is a finitely bounded strong amalgamation class. Fix $m\ge2$
and $\str C\in\K$. By Lemma~\ref{lem:extend} there is an embedding
$g\colon\str C\to\str T_N$ for some $N$. Colour each
$e\in\Emb(\str T_0,\str C)$ by $\chi(e)=\chi_m(g\circ e)$.
For each $f\in\Emb(\str T_{2m-3},\str C)$, Proposition~\ref{prop:colours}
applied to $g\circ f$ shows that $\chi$ attains all $m$ colours on
$f\circ\Emb(\str T_0,\str T_{2m-3})$. Hence
\[
 \str C\nrightarrow(\str T_{2m-3})^{\str T_0}_{m,m-1}.
\]
Thus $t_\K(\str T_0)\ge m$ for every $m\ge2$.
\end{proof}

\section{Conclusion}\label{sec:conclusion}

Let us describe the Fra\"iss\'e limit $\Trees$ of $\K$ explicitly.
The vertex set of $\Trees$ is the disjoint union of two copies $X$
and $Y$ of the set of all finitely supported functions $I\to\F$,
where $I$ is a countably infinite set. We put $U^{\Trees}=X$,
so the vertices in $X$ are red and those in $Y$ are blue.

To define $R^{\Trees}$, fix a linear order on $I$ isomorphic to the
order of the rationals and denote the resulting chain of levels
by $\mathbb Q_{\mathrm{lev}}$. As in $\str T_n$, two distinct red leaves split at the
first position where they differ and two distinct blue leaves at
the last. The relation $R^{\Trees}(a,b,c,d)$ holds if and only if
both splits are defined and $\lev(a,b)\le\lev(c,d)$.

It is straightforward to verify that $\Trees$ is homogeneous and
that $\Age(\Trees)=\K$. Consequently, $\Trees$ is a finitely bounded
homogeneous structure with no precompact Ramsey expansion.

One can show that $\Trees$ has very nice model-theoretic properties.
It has trivial algebraic closure (by strong amalgamation), is distal (and hence NIP) and
VC-minimal (and hence dp-minimal~\cite[Theorem~1.2(iii)]{GL}).

To prove distality, one can use an observation of Simon~\cite[after
Definition~2.19]{S}. It suffices to check that every $1$-type over
a finite set $A$ is determined by its restriction to a bounded
number of elements of $A$. Here five suffice.
VC-minimality can be checked directly from the definition. The open
and closed balls in the two trees, together with the two sets of
leaves and the singletons, form a directed family generating all
definable sets in one variable under Boolean combinations.

The automorphism group of $\Trees$ is not transitive, but it is easy to
modify the construction to make it transitive. Replace $U$ by the
equivalence relation of belonging to the same tree. For two
pairs $p,q$ with well-defined splits, record which of $<,=,>$
holds between $\lev(p)$ and $\lev(q)$, reversing the order
of levels if $p$ is blue. Interchanging the trees and reversing
the order of levels now gives an automorphism. Every Ramsey
expansion has to distinguish the two classes and thus recovers
$\Trees$.

\subsection{Arity restrictions}
The Ramsey expansion conjecture fails even for transitive,
finitely bounded, distal structures with trivial algebraic closure.
What if we restrict the arity of the relations?

The use of a quaternary relation in our example is essential.
Take two red and two blue leaves. We can change the relative order
of their two splits without changing the isomorphism type of any
of the four triples. In fact, one can show that $\Aut(\Trees)$ is
not topologically isomorphic to the automorphism group of any
homogeneous structure in a (possibly infinite) relational language of arity at most
three.

\medskip

For finite unary languages the answer is easy. Name each element
of a finite orbit by a unary predicate and put a copy of the
rational order on each infinite orbit. The product Ramsey theorem
then applies. This leaves us with two questions.

\begin{question}\label{q:binary}
Does every countable homogeneous structure in a finite relational
language of arity at most two admit a homogeneous Ramsey expansion
in a finite relational language?
\end{question}

\begin{question}\label{q:ternary}
Does the same hold if we allow relations of arity three in the
original language?
\end{question}

In both questions one can also ask for a finitely bounded expansion
when the original structure is finitely bounded, or just for a
precompact expansion (or, equivalently, finite Ramsey
degrees~\cite[Theorem~8.14]{Z}). We place no arity restriction on the
new relations.\footnote{Suppose that the original language has maximum
arity $r\ge2$. Among structures admitting a precompact homogeneous
Ramsey expansion, we know of no example in which every such expansion
requires a relation of arity greater than $r$.}

It is quite conceivable that the two answers are different.
We are more optimistic about a positive answer to
Question~\ref{q:binary}, as it is known to hold for several
classes of homogeneous structures for which a complete
classification is available (see e.g.~\cite{HK}).

\subsection{Amenability}
Another way of modifying the question is to weaken what we ask
of the expansion. By the Kechris--Pestov--Todorcevic
correspondence~\cite{KPT}, asking for a homogeneous Ramsey expansion
is the same as asking for a homogeneous expansion with extremely amenable
automorphism group. What if we only ask for amenability?

By Moore's result~\cite[Theorem~6.1]{Moore}, the
automorphism group $\Aut(\str M)$ of a countable homogeneous relational structure $\str M$
is amenable in the topology of pointwise convergence if and only if
$\Age(\str M)$ has the \emph{convex Ramsey property}. This means that for
every $\str A,\str B\in \Age(\str M)$ and
$\varepsilon>0$ there is some $\str C\in\Age(\str M)$ such that for every
colouring $\chi\colon\Emb(\str A,\str C)\to[0,1]$ one can choose a
random embedding $g\colon\str B\to\str C$ for which the expectations
\[
 \mathbb E[\chi(g\circ f)],\qquad f\in\Emb(\str A,\str B),
\]
differ pairwise by less than $\varepsilon$.

It turns out that this property is easy to prove for $\K$:
\begin{observation}\label{obs:convex}
The class $\K$ has the convex Ramsey property. In particular,
$\Aut(\Trees)$ is amenable.
\end{observation}
\begin{proof}
Fix $\str A,\str B\in\K$ and $\varepsilon>0$. We may assume that
$\str A$ embeds in $\str B$. Put $a:=\abs{\Lambda(\str A)}$ and
$b:=\abs{\Lambda(\str B)}$. Partition $[0,1]$ into a finite family
$\mathcal P$ of intervals of length less than $\varepsilon$.
By the finite Ramsey theorem, choose $N\ge b$ such that every
colouring of $\binom{[N]}a$ with colours in $\mathcal P$ is constant
on $\binom Ja$ for some $b$-subset $J$ of $[N]$.

We claim that $\str C=\str T_N$ works. Given a colouring
$\chi\colon\Emb(\str A,\str T_N)\to[0,1]$, let $w(I)$ be the average
of $\chi(e)$ over all embeddings $e$ with $\Lambda(e)=I$, for each
$I\in\binom{[N]}a$. Such embeddings exist by Lemma~\ref{lem:extend}.
Colour $I$ by the interval in $\mathcal P$ containing $w(I)$ and
choose $J$ as above.

Choose $g\colon\str B\to\str T_N$ uniformly at random among the
embeddings with $\Lambda(g)=J$, again using Lemma~\ref{lem:extend}.
Fix $f\in\Emb(\str A,\str B)$. The set $I=\Lambda(g\circ f)$ is
the same for every choice of $g$, since $J$ determines the increasing
map $g_*$ and $(g\circ f)_*=g_*\circ f_*$.

We claim that $g\circ f$ is uniform among the embeddings $e$ with
$\Lambda(e)=I$. Indeed, given two such embeddings $e,e'$, we have
$e_*=e'_*$ since both maps are increasing with the same image.
Thus $e'\circ e^{-1}$ preserves all split positions and extends to
an automorphism $\tau$ of $\str T_N$ by Lemma~\ref{lem:extend} with
$h$ the identity on $[N]$. Since $\tau$ fixes every level, the map $g\mapsto\tau\circ g$
gives a bijection between the choices of $g$ with $g\circ f=e$
and those with $g\circ f=e'$.

It follows that $\mathbb E[\chi(g\circ f)]=w(I)$. As $f$ varies,
all these expectations lie in the same interval since $I\in\binom Ja$,
so they differ pairwise by less than $\varepsilon$.
\end{proof}

Ivanov's question whether every
countable $\omega$-categorical structure with amenable automorphism
group admits an $\omega$-categorical expansion with extremely
amenable automorphism group (as stated in~\cite[Question~7.3]{EHN})
thus has a negative answer even for
finitely bounded homogeneous structures.

Evans, Hubi\v{c}ka and Ne\v{s}et\v{r}il~\cite[Corollary~3.11]{EHN}
showed that no $\omega$-categorical expansion of their sparse graph
has an amenable automorphism group. Recall, however, that this graph
has no homogeneous presentation in a finite relational language. This leaves us with the following question.

\begin{question}
Does every countable homogeneous structure in a finite relational
language admit a precompact homogeneous expansion with amenable
automorphism group? Can one choose such an expansion in a finite
relational language? If the original structure is finitely bounded,
can the expansion also be finitely bounded?
\end{question}

\section*{Acknowledgments}
ChatGPT (GPT-6.3~Astra) found an initial counterexample to the conjecture.
With the help of GPT-6.3~Astra and GPT-6.2~Sol, we isolated the
combinatorial core, simplified the construction substantially and wrote this
paper. We take full responsibility for the paper and are proud of it.

\end{document}